\documentclass[10pt]{amsart}
\usepackage[T1]{fontenc}
\usepackage[utf8]{inputenc}
\usepackage{lmodern}
\usepackage{amssymb,amsmath,amsthm}
\usepackage{enumitem}
\usepackage[textwidth=16cm,textheight=23.6cm,centering]{geometry}
\usepackage{xcolor}
\usepackage{graphicx}
\newif\ifshowcat
\showcattrue 
\ifshowcat
\usepackage{tikz}
\definecolor{pxK}{RGB}{62,36,22}
\definecolor{pxM}{RGB}{118,62,28}
\definecolor{pxO}{RGB}{218,136,68}
\definecolor{pxD}{RGB}{168,86,34}
\definecolor{pxB}{RGB}{192,108,46}
\definecolor{pxS}{RGB}{240,186,126}
\definecolor{pxL}{RGB}{248,240,226}
\definecolor{pxP}{RGB}{216,128,124}
\def\pxnext#1#2{#2\pxloop{#1}}
\def\pxloop#1#2{%
  \ifx#2\relax\else
    \ifx-#2\else
      \fill[px#2] (#1,\pxy) rectangle ++(1.02,1.02);
    \fi
    \expandafter\pxnext\expandafter{\the\numexpr#1+1\relax}%
  \fi
}
\newcommand{\sleepingcat}[1][0.21mm]{%
  \begin{tikzpicture}[x=#1, y=#1]
    \foreach \row [count=\r from 0] in {
      ---KK---------KK----------------,
      --KOOK-------KOOK---------------,
      --KPPOK-----KOPPK-KKKKKKK-------,
      --KPPPOKKKKKOPPPMOOSSSDDOKK-----,
      --KOOPODODODOPOOMOOOOODDOOOK----,
      -KOOOSODSDSDOSOOOMOOOOODDOOOK---,
      -KOOSSSOODOOSSSOOMOOOOOODDOODK--,
      -KDOOOOOOOOOOOOODMOOOOOOODODDOK-,
      -KOKOOKOOOOOKOOKOMOOOOOOOODDOOOK,
      -KOOKKOOOOOOOKKOOMOOOOOOOOOOOOOK,
      --KOOLLOPPPOLLOOMOOOOOOOOOODDOOK,
      --KOOLLLLPLLLLOOMOOOOOOOOODDOOOK,
      ---KOOLLLLLLLOOMOOOOOOOOOBBBODBK,
      ----KOOLLLLLOOMMMMMMMMMMBBBOOBK-,
      ----KSSMSSKKMMSSOOODDOODDOOBOBK-,
      ----KSSMSSK--KSSOOODDOODDOOOBK--,
      -----KKKKK----KKKKKKKKKKKKKKK---
    }{%
      \pgfmathtruncatemacro{\pxy}{16-\r}%
      \edef\pxtmp{\noexpand\pxloop{0}\row\noexpand\relax}%
      \pxtmp
    }%
  \end{tikzpicture}%
}
\DeclareRobustCommand{\authorcat}{%
  \texorpdfstring{\raisebox{\dimexpr\fontcharht\font`A+0.35pt\relax}[0pt][0pt]{\makebox[0pt][l]{\hspace{7.1mm}\sleepingcat[0.21mm]}}}{}%
}
\else
\DeclareRobustCommand{\authorcat}{}
\fi
\usepackage[colorlinks=true,linkcolor=blue!50!black,urlcolor=blue!50!black,citecolor=blue!50!black]{hyperref}

\newcommand{\NN}{\mathbb{N}}
\newcommand{\ZZ}{\mathbb{Z}}
\newcommand{\cS}{\mathrm{Sk}_A}
\newcommand{\cF}{\mathcal{F}}
\newcommand{\Tp}{\mathcal{T}^{+}}
\newcommand{\bd}{\partial}

\theoremstyle{plain}
\newtheorem{theorem}{Theorem}[section]
\newtheorem{proposition}[theorem]{Proposition}
\newtheorem*{thurston}{Conjecture}
\newtheorem{mainthm}{Theorem}

\newtheorem{maincor}[mainthm]{Corollary}
\theoremstyle{definition}
\newtheorem{remark}[theorem]{Remark}

\title{Proof of Thurston's positivity conjecture}
\author{Semeon Arthamonov}
\address{S.A.: Beijing Institute of Mathematical Sciences and Applications (BIMSA), Beijing, China}
\email{arthamonov@bimsa.cn}
\author[Daniil Sarafannikov]{Daniil \authorcat Sarafannikov}
\address{D.Sar.: Qiuzhen College, Tsinghua University, Beijing, China}
\email{sardanis123@gmail.com}
\author{Dmitry Solovyev}
\address{D.Sol.: Beijing Institute of Mathematical Sciences and Applications (BIMSA), Beijing, China}
\email{dimsol42@gmail.com}
\date{}

\begin{document}

\begin{abstract}
We prove Thurston's positive basis conjecture for general surfaces with or without boundary. This extends previously known particular cases of the torus and surfaces with boundary to a theorem for general oriented surfaces. Using induction on the geometric intersection number, we reduce the statement of Thurston's positive basis conjecture, as well as its analogue for bands, to products of two simple closed curves. Combined with Queffelec's band positivity theorem, this proves Thurston's conjecture for closed surfaces of genus at least two and for surfaces with boundary.
\end{abstract}

\maketitle

\section{Introduction}

Let $\Sigma$ be a compact oriented surface and $\cS(\Sigma)$ its Kauffman bracket skein algebra over $\ZZ[A^{\pm 1}]$ \cite{Prz91,Tur91}. As a $\ZZ[A^{\pm 1}]$-module, $\cS(\Sigma)$ has a basis consisting of multicurves \cite{Prz91}, and applying the Chebyshev polynomials $S_m$ of the second kind or $T_m$ of the first kind to the components of each multicurve $\mu$ according to their multiplicities yields the bases of \emph{bands} $S(\mu)$ and \emph{bracelets} $T(\mu)$. Motivated by the Fock--Goncharov positivity conjecture \cite{FG06}, Thurston formulated the following quantum positivity conjecture.

\begin{thurston}[Thurston {\cite[Conj.~4.20]{Thu14}}]
The bracelet basis of $\cS(\Sigma)$ has structure constants in $\NN[A^{\pm 1}]$.
\end{thurston}

Much is already known about this conjecture. Thurston proved its classical limit $A = 1$ \cite{Thu14}, and lower bounds of L\^e \cite{Le18} and L\^e--Thurston--Yu \cite{LTY21} show that Chebyshev polynomials are unavoidable in any positive basis. At the quantum level, positivity holds for the closed torus by the Frohman--Gelca formula \cite{FG00}, for the four-holed sphere and the one-holed torus by Bousseau \cite{Bou23}, and for all surfaces with non-empty boundary by Mandel and Qin \cite[Thm.~9.10]{MQ23}, who identified bracelets with the quantum theta functions proved positive by Davison and Mandel \cite{DM21}. For closed surfaces of genus at least two, however, cluster algebra techniques are not available. Using a categorification of skein modules by $\mathfrak{gl}_2$ foams \cite{QW21}, Queffelec proved in \cite[Thm.~4.7]{Q22} that the band basis has positive structure constants on every compact oriented surface other than the closed torus. Because $T_m = S_m - S_{m-2}$ for $m \ge 2$, positivity of bands does not directly imply positivity of bracelets.

In this note we show that positivity for arbitrary multicurves reduces to products of two simple closed curves.

\begin{mainthm}[Theorem~\ref{thm:two}]\label{thm:A}
If $xy$ is an $\NN[A^{\pm 1}]$-linear combination of bracelets for all simple closed curves $x, y$ on $\Sigma$, then $T(\mu)T(\nu)$ is an $\NN[A^{\pm 1}]$-linear combination of bracelets for all multicurves $\mu, \nu$. The same holds for bands.
\end{mainthm}

\begin{maincor}[with \cite{Q22}]\label{cor:B}
Thurston's conjecture holds for every closed oriented surface of genus at least two, and for every compact oriented surface with non-empty boundary when the bracelets of boundary-parallel curves $\bd$ are defined by Chebyshev polynomials $T_k(\bd)$.
\end{maincor}

The deduction of Corollary~\ref{cor:B} from Theorem~\ref{thm:A} is immediate: every simple closed curve is a band, and by~\eqref{eq:tri} below every band is a sum of bracelets, so band positivity of $xy$ implies that $xy$ is an $\NN[A^{\pm 1}]$-linear combination of bracelets.

The proof of Theorem~\ref{thm:A} proceeds by induction on the geometric intersection number $i(\mu,\nu)$. For a fixed curve $x$, we consider the filtration $\cF_n^x$ spanned by bracelets $T(\lambda)$ with $i(x,\lambda) \le n$. Intersection filtrations of skein algebras are standard \cite{Le15,Mul16,PS19,FKL21}, and $\cF_n^x$ agrees with the filtration by Muller's crossing number with $x$ \cite[Rem.~4.8]{Mul16}. Unlike multiplication by an arc, which strictly lowers positive crossing number \cite[Lemma~4.11]{Mul16}, multiplication by a closed curve $x$ preserves $\cF_n^x$ \cite[Rem.~4.12]{Mul16} and acts on the leading layer by fractional Dehn twists. More precisely, if $N = i(x,\mu) > 0$, then
\[
x\,T(\mu) \in A^N T(R_x\mu) + A^{-N} T(R_x^{-1}\mu) + \cF_{N-2}^x,
\]
where $R_x$ shifts the $N$ arcs of $\mu$ across a collar of $x$ by one step, so that $R_x^N$ is the right-handed Dehn twist about $x$. Fractional Dehn twists appear in \cite[\S4.3]{CM12} and in skein-theoretic work of Detcherry and coauthors \cite{DW21,DS25,BD25}, where the bangle version of this formula modulo $\cF_{N-1}^x$ is used in \cite[Lemma~2.7]{DS25} and \cite[Lemma~3.3]{BD25}. In Proposition~\ref{prop:top} we give a self-contained proof with the sharper error term $\cF_{N-2}^x$ for all $T_k(x)$ and all three bases. On the closed torus the error term vanishes and one recovers the Frohman--Gelca formula, while on an arbitrary surface $\cS(\Sigma)$ behaves to leading order like a quantum torus along every curve, matching the associated graded algebras of \cite{PS19,FKL21} and the quantum torus degenerations of \cite{BKL23,DS25}.

To pass from single curves to higher bracelets $T_k(x)$ without losing positivity, we track the exact error term $D_x(\mu) = x\,T(\mu) - A^N T(R_x\mu) - A^{-N} T(R_x^{-1}\mu) \in \cF_{N-2}^x$. The Chebyshev recursion for $T_k(x)$ induces an inhomogeneous recursion for the lower-order part of $T_k(x)T(\mu)$ whose explicit solution, given in Proposition~\ref{prop:exact}, expresses it as a sum of bands $S_r(x)$ multiplying error terms $D_x(R_x^{\pm j}\mu)$ with no minus signs. Together with Muller's inequality for splitting multicurves and the reflection anti-automorphism for reversing products, this lowers the intersection number in every case where at least one factor is not a single curve, completing the induction in Theorem~\ref{thm:two}.

\section{Preliminaries}\label{sec:prelim}

\subsection*{Conventions and the three bases}

A \emph{curve} is a non-contractible simple closed curve on $\Sigma$, considered up to isotopy (curves parallel to the boundary are allowed and treated like all others). A \emph{multicurve} is an isotopy class of finite collections of disjoint curves on $\Sigma$, written multiplicatively as $\mu = \prod_j c_j^{m_j}$ where the $c_j$ are pairwise non-isotopic and $m_j \ge 1$ (including the empty multicurve $\emptyset$). We write $\mu_c \ge 0$ for the multiplicity of a curve $c$ in $\mu$, and $i(\mu,\nu) = \sum_{j,l} m_j n_l\, i(c_j, d_l)$ for the geometric intersection number of $\mu = \prod_j c_j^{m_j}$ and $\nu = \prod_l d_l^{n_l}$ (in particular, $i(x,\mu) = \sum_j m_j\, i(x, c_j)$ for a single curve $x$).

\begin{figure}[htbp]
    \centering
    \includegraphics[width=0.68\linewidth]
        {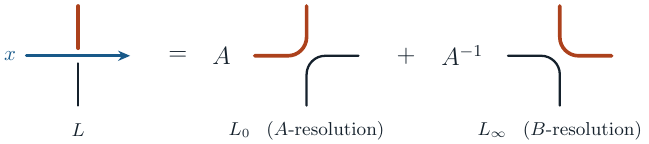}
    \caption{The skein relation at a crossing of $x$,
    oriented to the right, over a vertical arc.
    The upper half-arc, indicated by the heavier line,
    turns backwards along $x$ in the $A$-resolution
    and forwards in the $B$-resolution.}
    \label{fig:tbp-skein}
\end{figure}

The Kauffman bracket skein algebra $\cS(\Sigma)$ is spanned over $\ZZ[A^{\pm 1}]$ by isotopy classes of framed links in $\Sigma \times [0,1]$ modulo the skein relation in Figure~\ref{fig:tbp-skein} (with its \emph{$A$-resolution} and \emph{$B$-resolution}) and the trivial-loop relation $L \sqcup O = -(A^2 + A^{-2})L$, where $O$ is a contractible loop. Multiplication $\alpha\beta$ places $\alpha$ above $\beta$ in $\Sigma \times [0,1]$. For full details, see for instance \cite[\S3]{Mul16}.

For a multicurve $\mu = \prod_j c_j^{m_j}$, we consider three elements of $\cS(\Sigma)$:
\begin{itemize}
\item the \emph{bangle}, which is the multicurve $\mu = \prod_j c_j^{m_j}$ itself ($m_j$ parallel copies of $c_j$),
\item the \emph{bracelet}, $T(\mu) = \prod_j T_{m_j}(c_j)$, and
\item the \emph{band}, $S(\mu) = \prod_j S_{m_j}(c_j)$.
\end{itemize}
For the empty multicurve we set $\emptyset = T(\emptyset) = S(\emptyset) = 1$, and for a single curve $c$ with $k \ge 1$ we have $T(c^k) = T_k(c)$ and $S(c^k) = S_k(c)$. Here $T_m$ and $S_m$ satisfy the common recursion $P_{m+1} = X P_m - P_{m-1}$ with initial values $T_0 = 2$, $S_0 = 1$, and $T_1 = S_1 = X$. (In the sums below, when a multiplicity $\lambda_c$ drops to $0$, the corresponding factor is omitted and contributes $1$, not $T_0 = 2$.)

Define a partial order $\lambda \preceq \mu$ by requiring $\lambda_c \le \mu_c$ and $\lambda_c \equiv \mu_c \pmod 2$ for every curve $c$ (so $\lambda$ is obtained from $\mu$ by deleting pairs of parallel copies of components). Write $\lambda \prec \mu$ if $\lambda \preceq \mu$ and $\lambda \ne \mu$. Expanding $X^m$ and $S_m(X)$ in terms of $1$ and $T_r(X)$ ($r \ge 1$) componentwise gives
\begin{equation}\label{eq:tri}
\mu = \sum_{\lambda \preceq \mu} a_{\lambda\mu}\, T(\lambda), \qquad
S(\mu) = \sum_{\lambda \preceq \mu} T(\lambda), \qquad
a_{\lambda\mu} \in \NN = \{0,1,\dots\},\quad a_{\mu\mu} = 1.
\end{equation}
Three immediate consequences follow from \eqref{eq:tri}:
\begin{itemize}
\item The transitions from bracelets to bangles and bands are unitriangular with respect to $\preceq$, so bracelets and bands form bases of $\cS(\Sigma)$.
\item Every $\NN[A^{\pm 1}]$-linear combination of bangles or bands is an $\NN[A^{\pm 1}]$-linear combination of bracelets.
\item For any curve $x$, all three bases define the same filtration $\cF_n^x = \mathrm{span}_{\ZZ[A^{\pm 1}]}\{T(\lambda) : i(x,\lambda) \le n\}$ (we set $\cF_n^x = 0$ for $n < 0$).
\end{itemize}
We extend $i(x,\cdot)$ to all of $\cS(\Sigma)$ by letting $i(x,y)$ be the largest $i(x,\lambda)$ over the bangles $\lambda$ appearing with non-zero coefficient in the bangle expansion of $y$ (with $i(x,0) = -\infty$). By \eqref{eq:tri}, this agrees with the geometric intersection number on all three bases: $i(x,\mu) = i(x,T(\mu)) = i(x,S(\mu))$ for every multicurve $\mu$. It coincides with Muller's crossing number, denoted $\mu(x,y)$ in \cite[\S4.2]{Mul16}: the bangles are his basis of simple multicurves \cite[Lemma~4.1]{Mul16}, and for a simple multicurve $\lambda$ his minimal crossing number with $x$ is $i(x,\lambda)$ \cite[Cor.~4.5]{Mul16}. Since the bangles form a basis, $i(x,y)\le n$ means that $y$ lies in the span of the bangles $\lambda$ with $i(x,\lambda)\le n$, which is $\cF_n^x$ by the last item above. Thus $\cF_n^x = \{y \in \cS(\Sigma) : i(x,y) \le n\}$ is Muller's filtration \cite[Rem.~4.8]{Mul16}, and by \cite[Lemma~4.7]{Mul16} we have Muller's inequality
\[
i(x,yz) \le i(x,y) + i(x,z) \qquad\text{for all } y, z \in \cS(\Sigma).
\]

Let $\Tp \subset \cS(\Sigma)$ be the set of $\NN[A^{\pm 1}]$-linear combinations of bracelets, and let $\mathcal{S}^+ \subset \cS(\Sigma)$ be the set of $\NN[A^{\pm 1}]$-linear combinations of bands. If $i(\mu,\nu) = 0$, then $T(\mu)T(\nu) \in \Tp$ by the identity $T_a T_b = T_{a+b} + T_{|a-b|}$, and similarly $S(\mu)S(\nu) \in \mathcal{S}^+$ via $S_a S_b = \sum_{j=0}^{\min(a,b)} S_{a+b-2j}$. Reflecting the thickening interval $[0,1]$ defines a ring anti-automorphism $Z \mapsto \overline{Z}$ of $\cS(\Sigma)$: it reverses the order of multiplication ($\overline{YZ} = \overline{Z}\,\overline{Y}$), sends $A \mapsto A^{-1}$, and fixes every multicurve (hence also every bracelet and band). In particular, $Z \in \Tp$ if and only if $\overline{Z} \in \Tp$, so $T(\mu)T(\nu) \in \Tp$ if and only if $T(\nu)T(\mu) \in \Tp$ (and similarly for $\mathcal{S}^+$).

\subsection*{Fractional twists}

\begin{figure}[htbp]
    \centering
    \includegraphics[width=0.98\linewidth]
        {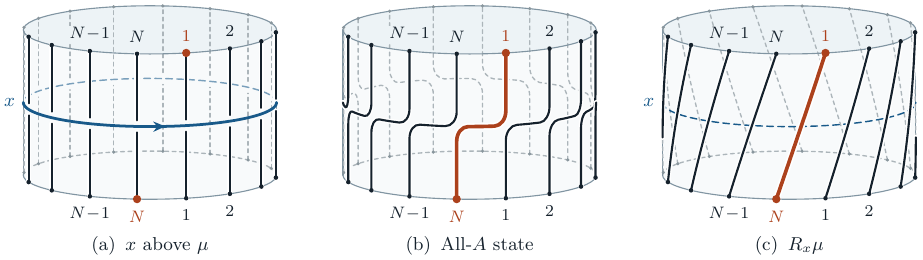}
    \caption{A collar of $x$, with the endpoints on both
    boundary components numbered cyclically in the
    direction of $x$.
    (a) The diagram of $x$ above $\mu$.
    (b) The all-$A$ resolution joins each lower endpoint $j$
    to the upper endpoint $j+1$, with indices taken
    modulo $N$.
    (c) After an isotopy, the resulting arcs give
    $R_x\mu$. The heavier strand joins $N$ to $1$.
    The all-$B$ resolution gives $R_x^{-1}\mu$ by the
    opposite shift. Light dashed strands lie on the
    back of the cylinder.}
    \label{fig:tbp-collar}
\end{figure}

Let $N = i(x,\mu) > 0$. Place $\mu$ in the standard position of Dehn--Thurston coordinates for a pants decomposition containing $x$ \cite{PH92} (straight lines on the torus). A thin collar $U$ of $x$ meets $\mu$ in $N$ vertical arcs. Orient $x$ arbitrarily and number the $N$ endpoints on each boundary component of $U$ cyclically along $x$. Define $R_x\mu$ by replacing the $N$ vertical arcs with arcs joining each endpoint $j$ on the right boundary of $U$ to endpoint $j+1$ on the left boundary (modulo $N$). This is independent of the orientation of $x$, matches the all-$A$ resolution of $x$ above $\mu$ inside $U$, and gives the fractional Dehn twist of order $1/N$ along $x$ \cite[\S4.3]{CM12}, \cite[\S3]{BD25} (see Figure~\ref{fig:tbp-collar}).

The right-handed Dehn twist about $x$ shifts the twist coordinate along $x$ by $N$, whereas $R_x$ shifts it by $1$ and leaves all other coordinates unchanged. Twist coordinates can be defined relatively in this way \cite[\S3]{BD25}. Consequently:
\begin{itemize}
\item All $R_x^j\mu$ ($j \in \ZZ$) are in standard position, pairwise distinct, and satisfy $i(x, R_x^j\mu) = N$.
\item $R_x^N$ is the right-handed Dehn twist about $x$.
\item Components of $\mu$ disjoint from $x$ are fixed, while all other components continue to meet $x$.
\end{itemize}
On the torus, indexing multicurves by $\ZZ^2 / \{\pm 1\}$ (with $(a,b)$ denoting $\gcd(a,b)$ parallel copies of the corresponding curve) and setting $x = (1,0)$, we have $R_x(a,b) = (a+1,b)$ for $b > 0$. By Proposition~\ref{prop:top}, $R_x\mu$ is the unique multicurve $\lambda$ with $i(x,\lambda) = N$ whose bracelet appears in $x\,T(\mu)$ with coefficient $A^N$, so $R_x\mu$ is independent of the choice of pants decomposition.

\section{Reduction to two curves}\label{sec:proofs}

\begin{proposition}[cf.\ {\cite[Lemma~2.7]{DS25}}, {\cite[Lemma~3.3]{BD25}} for $k=1$]\label{prop:top}
Let $x$ be a simple closed curve. Then $x\,\cF_n^x \subseteq \cF_n^x$ for all $n$. If $\mu$ is a multicurve with $N = i(x,\mu) > 0$, then for every $k \ge 0$,
\[
T_k(x)T(\mu) - A^{kN}T(R_x^k\mu) - A^{-kN}T(R_x^{-k}\mu) \in \cF_{N-2}^x.
\]
For $N > 0$, on the quotient $\cF_N^x / \cF_{N-1}^x$, the operator $Y_x[T(\lambda)] = A^N[T(R_x\lambda)]$ is invertible and multiplication by $x$ acts as $Y_x + Y_x^{-1}$. The same statements hold when bracelets $T(\cdot)$ are replaced by bands $S(\cdot)$ or bangles (with $T_k(x)$ unchanged on the left).
\end{proposition}

\begin{proof}
We divide the proof into three steps.

\emph{(a) Preservation of the filtration.}
Since $i(x,x) = 0$, Muller's inequality gives $i(x,xy) \le i(x,y)$, that is, $x\,\cF_n^x \subseteq \cF_n^x$. Likewise, left or right multiplication by any $z \in \cS(\Sigma)$ with $i(x,z) = 0$, for instance any element supported away from a collar of $x$, preserves $\cF_n^x$.

\emph{(b) The case $k = 1$: only the two extreme resolutions survive.}
Write $\mu = \mu_x \mu_0$ in standard position, where $\mu_x$ consists of the components meeting $x$ and $\mu_0$ of those disjoint from $x$. For any $\lambda \prec \mu_x$, the multiplicity of at least one component meeting $x$ drops by at least $2$, so $i(x,\lambda) \le N - 2$. Thus $T(\mu_x) \equiv \mu_x \pmod{\cF_{N-2}^x}$, and by~(a) we have $x\,T(\mu_x) \equiv x\,\mu_x \pmod{\cF_{N-2}^x}$. It therefore suffices to analyze the resolutions of the diagram of $x$ above $\mu_x$.

Fix an orientation of $x$, and let $p_1, \dots, p_N$ be the crossings in cyclic order along $x$ (with indices modulo $N$). Consider a resolution $s$ obtained by choosing an $A$- or $B$-resolution at each crossing. At every crossing, the $A$-resolution turns the half-arc on the left of $x$ backwards along $x$ and the half-arc on the right forwards, whereas the $B$-resolution does the opposite. Hence, if $p_j$ and $p_{j+1}$ are resolved in the same way, the segment $p_j p_{j+1} \subset x$ is joined to half-arcs on opposite sides of $x$ and the resulting strand crosses $x$ once, whereas if they are resolved differently, the strand is a turnback with both ends on the same side of $x$ and can be pushed off $x$. This is the local analysis in the proof of \cite[Lemma~4.11]{Mul16}, where $x$ is an arc (see Figure~\ref{fig:tbp-state}).

\begin{figure}[htbp]
    \centering
    \includegraphics[width=0.91\linewidth]
        {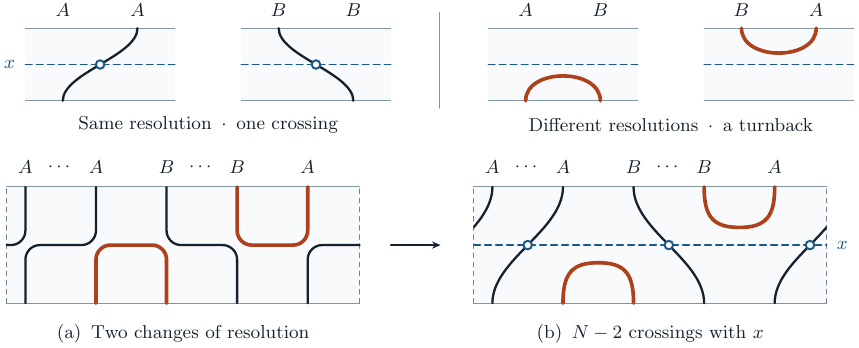}
    \caption{The upper panels show the four possible
    configurations of the strand along $p_jp_{j+1}$
    after isotopy. Equal resolutions give a strand
    crossing $x$ once, whereas different resolutions
    give a turnback.
    In the lower panels, the vertical sides of each
    strip are identified.
    (a) A resolution with exactly two changes of
    resolution.
    (b) Pushing the two turnbacks off $x$ leaves
    $N-2$ crossings, including the one arising from
    $p_Np_1$. The ellipses indicate repeated resolutions.}
    \label{fig:tbp-state}
\end{figure}
Let $s_j \in \{A, B\}$ be the resolution at $p_j$, put $s_{N+1}=s_1$,
and denote by
\[
    m(s)=\#\{1\leq j\leq N : s_j\neq s_{j+1}\}
\]
the number of changes of resolution along $x$.
After pushing the turnbacks off $x$, exactly $N-m(s)$
strands cross the core of the collar. Thus the
multicurve $\lambda_s$ formed by the essential circles
of $s$ satisfies
\[
    i(x,\lambda_s)\leq N-m(s).
\]
Since the numbers of transitions $AB$ and $BA$ in a
cyclic word coincide, $m(s)$ is even. Hence, unless
$s$ is the all-$A$ or the all-$B$ resolution, we have
$m(s)\geq 2$, and the contribution of $s$ lies in
$\cF_{N-2}^x$.

The all-$A$ resolution replaces the $N$ arcs of $\mu_x$ in a collar of $x$ by the arcs shifted by one step: it is $R_x\mu_x$, with coefficient $A^N$. The all-$B$ resolution gives $R_x^{-1}\mu_x$ with coefficient $A^{-N}$. Both are in standard position, so they have no trivial circles and all their components meet $x$. Hence $R_x^{\pm 1}\mu_x \equiv T(R_x^{\pm 1}\mu_x) \pmod{\cF_{N-2}^x}$, and
\[
x\,T(\mu_x) \equiv A^N T(R_x\mu_x) + A^{-N} T(R_x^{-1}\mu_x) \pmod{\cF_{N-2}^x}.
\]
Finally, multiply on the right by $T(\mu_0)$. By~(a) this preserves $\cF_{N-2}^x$. We have $T(\mu_x)T(\mu_0) = T(\mu)$, and since $R_x^{\pm 1}\mu_x$ is disjoint from $\mu_0$ and shares no component with it (every component of $R_x^{\pm 1}\mu_x$ meets $x$), we also have $T(R_x^{\pm 1}\mu_x)T(\mu_0) = T(R_x^{\pm 1}\mu)$. This proves the case $k = 1$.

\emph{(c) Arbitrary $k$, bands, and bangles.}
The case $k = 0$ is immediate from $T_0(x) = 2$, and $k = 1$ was proved in~(b). For $k \ge 2$, assume the formula for $k-1$ and $k-2$. Since $x\,\cF_{N-2}^x \subseteq \cF_{N-2}^x$ and $i(x,R_x^{\pm(k-1)}\mu) = N$, applying~(b) to $R_x^{\pm(k-1)}\mu$ inside the Chebyshev recursion $T_k(x) = x\,T_{k-1}(x) - T_{k-2}(x)$ yields, modulo $\cF_{N-2}^x$,
\begin{align*}
T_k(x)T(\mu)
&\equiv A^{(k-1)N}x\,T(R_x^{k-1}\mu) + A^{-(k-1)N}x\,T(R_x^{-(k-1)}\mu) \\
&\qquad - A^{(k-2)N}T(R_x^{k-2}\mu) - A^{-(k-2)N}T(R_x^{-(k-2)}\mu) \\
&\equiv \bigl(A^{kN}T(R_x^k\mu) + A^{(k-2)N}T(R_x^{k-2}\mu)\bigr)
  + \bigl(A^{-(k-2)N}T(R_x^{-(k-2)}\mu) + A^{-kN}T(R_x^{-k}\mu)\bigr) \\
&\qquad - A^{(k-2)N}T(R_x^{k-2}\mu) - A^{-(k-2)N}T(R_x^{-(k-2)}\mu) \\
&= A^{kN}T(R_x^k\mu) + A^{-kN}T(R_x^{-k}\mu).
\end{align*}
The classes $[T(\lambda)]$ with $i(x,\lambda) = N$ form a basis of $\cF_N^x / \cF_{N-1}^x$, on which the operator $Y_x[T(\lambda)] = A^N[T(R_x\lambda)]$ is invertible (with $Y_x^{-1}[T(\lambda)] = A^{-N}[T(R_x^{-1}\lambda)]$) and multiplication by $x$ acts as $Y_x + Y_x^{-1}$.

For bands and bangles, we have $S(\mu_x) \equiv \mu_x \equiv T(\mu_x) \pmod{\cF_{N-2}^x}$, and likewise for $R_x^{\pm 1}\mu_x$. Multiplying by $S(\mu_0)$ or $\mu_0$ instead of $T(\mu_0)$ at the end of~(b), and repeating the induction in~(c), gives the same statements in the band and bangle bases.
\end{proof}

For a multicurve $\lambda$ with $i(x,\lambda) = N > 0$, define the single-copy error terms by
\[
D_x(\lambda) = x\,T(\lambda) - A^N T(R_x\lambda) - A^{-N} T(R_x^{-1}\lambda), \qquad
D_x^S(\lambda) = x\,S(\lambda) - A^N S(R_x\lambda) - A^{-N} S(R_x^{-1}\lambda).
\]
By Proposition~\ref{prop:top}, both lie in $\cF_{N-2}^x$. Moreover, $D_x(\lambda)$ is a linear combination of bracelets $T(\tau)$ with $i(x,\tau) \le N - 2$, whereas $i(x, R_x^{\pm 1}\lambda) = N$. Thus $D_x(\lambda)$ and $A^N T(R_x\lambda) + A^{-N} T(R_x^{-1}\lambda)$ have disjoint supports in the bracelet basis, and since $A^{\pm N} \in \NN[A^{\pm 1}]$, we have $x\,T(\lambda) \in \Tp$ if and only if $D_x(\lambda) \in \Tp$ (and similarly $x\,S(\lambda) \in \mathcal{S}^+$ if and only if $D_x^S(\lambda) \in \mathcal{S}^+$).

\begin{proposition}\label{prop:exact}
Let $x$ be a curve, $\mu$ a multicurve with $N = i(x,\mu) > 0$, and $k \ge 0$. Set $g_0 = D_x(\mu)$, $g_j = A^{jN}D_x(R_x^j\mu) + A^{-jN}D_x(R_x^{-j}\mu)$ for $j \ge 1$, and $h_j = \sum_{t \in \{-j, -j+2, \dots, j\}} A^{tN} D_x^S(R_x^t\mu)$. Then
\begin{align*}
T_k(x)T(\mu) &= A^{kN}T(R_x^k\mu) + A^{-kN}T(R_x^{-k}\mu) + \sum_{j=0}^{k-1} S_{k-1-j}(x)\, g_j, \\
S_k(x)S(\mu) &= \sum_{t \in \{-k, -k+2, \dots, k\}} A^{tN} S(R_x^t\mu) + \sum_{j=0}^{k-1} S_{k-1-j}(x)\, h_j.
\end{align*}
\end{proposition}

\begin{proof}
Let $L_k = A^{kN}T(R_x^k\mu) + A^{-kN}T(R_x^{-k}\mu)$ be the leading terms (with $L_0 = 2T(\mu) = T_0(x)T(\mu)$), and set $C_k = T_k(x)T(\mu) - L_k$. Then $C_0 = 0$ and $C_1 = g_0$.

Multiplying $L_{k-1}$ by $x$ and substituting the definition of $D_x(R_x^{\pm(k-1)}\mu)$ gives $x L_{k-1} = L_k + L_{k-2} + g_{k-1}$, or equivalently
\[
L_k = x L_{k-1} - L_{k-2} - g_{k-1},
\]
for all $k \ge 2$. Subtracting this from the Chebyshev recursion $T_k(x)T(\mu) = x\,T_{k-1}(x)T(\mu) - T_{k-2}(x)T(\mu)$ yields the inhomogeneous recursion
\[
C_k = x C_{k-1} - C_{k-2} + g_{k-1}.
\]
Using $x S_m(x) = S_{m+1}(x) + S_{m-1}(x)$ (with $S_{-1} = 0$, $S_0 = 1$), direct substitution shows that the sum $\sum_{j=0}^{k-1} S_{k-1-j}(x)\, g_j$ satisfies the same recursion with the same initial values at $k = 0, 1$.

For bands, the calculation is identical: the leading part $L^S_k = \sum_{t \in \{-k, -k+2, \dots, k\}} A^{tN} S(R_x^t\mu)$ satisfies $L^S_k = x L^S_{k-1} - L^S_{k-2} - h_{k-1}$ for all $k \ge 2$.
\end{proof}

\begin{remark}\label{rem:ww}
On the one-holed torus, the error term $C_k$ in the proof of Proposition~\ref{prop:exact} is (up to the reflection $Z \mapsto \overline{Z}$ and the boundary factor $\bd + A^2 + A^{-2}$) the discrepancy from the Frohman--Gelca formula studied by Wang and Wong \cite[Def.~2.5]{WW26}, and the inhomogeneous recursion $C_k = x C_{k-1} - C_{k-2} + g_{k-1}$ is a special case of their recursion rule \cite[Thm.~3.1, Cor.~3.4]{WW26}. Working with the intersection filtration $\cF_n^x$ extends this recursion from the one-holed torus to every curve on any surface. Moreover, solving the recursion explicitly in terms of the Chebyshev polynomials $S_r(x)$ of the second kind eliminates the subtraction $-C_{k-2}$, which is what makes the positivity induction in Theorem~\ref{thm:two} possible.
\end{remark}

\begin{theorem}\label{thm:two}
If $xy \in \Tp$ for all simple closed curves $x, y$ on $\Sigma$, then $T(\mu)T(\nu) \in \Tp$ for all multicurves $\mu, \nu$. The same holds for bands.
\end{theorem}

\begin{proof}
We proceed by induction on $n = i(\mu,\nu) \ge 0$.

\emph{Base case ($n = 0$).}
If $i(\mu,\nu) = 0$, then $\mu$ and $\nu$ are disjoint (possibly sharing isotopic components), so $T(\mu)T(\nu) \in \Tp$ by the identity $T_a T_b = T_{a+b} + T_{|a-b|}$.

\emph{Inductive step ($n \ge 1$).}
Assume that $T(\alpha)T(\beta) \in \Tp$ whenever $i(\alpha,\beta) < n$, and let $i(\mu,\nu) = n$.

We first strip components that do not contribute to the intersection number. Write $\mu = \mu_1 \mu_0$, where $\mu_0$ consists of the components of $\mu$ disjoint from $\nu$ and $\mu_1$ consists of the remaining components, so $T(\mu) = T(\mu_0)T(\mu_1)$. For every component $d$ of $\mu_0$, we have $i(d,T(\mu_1)) = i(d,T(\nu)) = 0$, so Muller's inequality gives $i(d,T(\mu_1)T(\nu)) = 0$. Every multicurve $\tau$ appearing in the bracelet expansion of $T(\mu_1)T(\nu)$ therefore satisfies $i(\mu_0,\tau) = 0$, so $T(\mu_0)T(\tau) \in \Tp$ by the base case. Hence it suffices to show that $T(\mu_1)T(\nu) \in \Tp$. Applying the same reduction on the right to $\nu$, we may assume that every component of $\mu$ meets $\nu$ and every component of $\nu$ meets $\mu$. In particular, both $\mu$ and $\nu$ are non-empty, and $i(\mu,\nu) = n$ is unchanged.

We distinguish three cases according to the structure of $\mu$.
\begin{itemize}
\item \emph{Case 1: $\mu$ has at least two distinct components.}
Separate one component $c$ with its multiplicity $k = \mu_c \ge 1$, writing $\mu = c^k \mu'$ with $\mu' \ne \emptyset$ and $T(\mu) = T_k(c)T(\mu')$. Since every component of $\mu$ meets $\nu$, both $i(c^k,\nu) \ge 1$ and $i(\mu',\nu) \ge 1$. In particular $i(\mu',\nu) < n$, so by the induction hypothesis
\[
T(\mu')T(\nu) = \sum_\tau a_\tau T(\tau), \qquad a_\tau \in \NN[A^{\pm 1}].
\]
Since $c$ is disjoint from $\mu'$, we have $i(c,T(\mu')) = 0$, and Muller's inequality gives
\[
i(c,\tau) \le i\bigl(c, T(\mu')T(\nu)\bigr) \le i(c,T(\nu)) = i(c,\nu)
\]
for every $\tau$ with $a_\tau \ne 0$. Therefore
\[
i(c^k,\tau) = k\,i(c,\tau) \le k\,i(c,\nu) = n - i(\mu',\nu) < n.
\]
Hence $T(\mu)T(\nu) = \sum_\tau a_\tau\, T_k(c)T(\tau)$ lies in $\Tp$ by the induction hypothesis. Figure~\ref{fig:tbp-splitting} illustrates the two
applications of induction in this case.

\begin{figure}[htbp]
    \centering
    \includegraphics[width=0.91\linewidth]
        {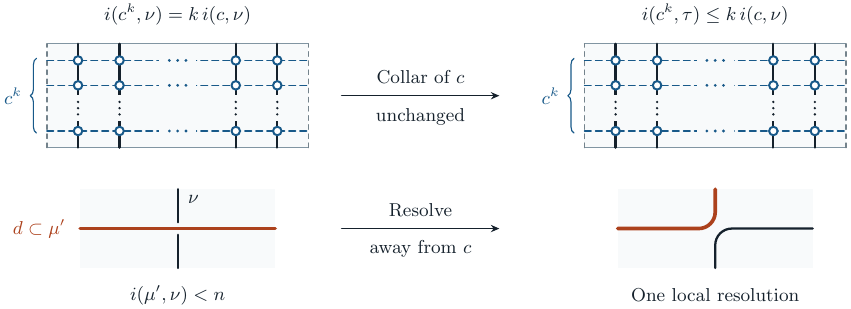}
    \caption{Case~1 of Theorem~\ref{thm:two}, where
    $\mu=c^k\mu'$ and $\mu'\neq\emptyset$.
    The first application of induction uses
    $i(\mu',\nu)<n$.
    Resolving crossings of $\mu'$ with $\nu$ leaves
    the collar of $c$ unchanged, as illustrated by
    the local resolution on a component $d$ of $\mu'$.
    For each $\tau$ in the resulting bracelet
    expansion, Muller's inequality gives
    $i(c^k,\tau)\leq k\,i(c,\nu)
    =n-i(\mu',\nu)<n$,
    allowing a second application of induction.}
    \label{fig:tbp-splitting}
\end{figure}

\item \emph{Case 2: $\mu = c^k$ has a single component with multiplicity $k \ge 2$.}
Set $N = i(c,\nu) \ge 1$, so $n = kN$ and $N < n$. Apply Proposition~\ref{prop:exact} to $T_k(c)T(\nu)$:
\[
T_k(c)T(\nu) = A^{kN}T(R_c^k\nu) + A^{-kN}T(R_c^{-k}\nu) + \sum_{j=0}^{k-1} S_{k-1-j}(c)\, g_j.
\]
The two leading terms lie in $\Tp$. For every $j \ge 0$, we have $i(c,R_c^{\pm j}\nu) = N < n$, so $c\,T(R_c^{\pm j}\nu) \in \Tp$ by the induction hypothesis, and therefore $D_c(R_c^{\pm j}\nu) \in \Tp \cap \cF_{N-2}^c$. Hence each $g_j$ is an $\NN[A^{\pm 1}]$-linear combination of bracelets $T(\lambda')$ with $i(c,\lambda') \le N - 2$ (in particular, $g_j = 0$ if $N = 1$). By \eqref{eq:tri}, each $S_{k-1-j}(c)$ is a sum of terms $T_r(c)$ with $1 \le r \le k - 1 - j$ (and $1$ when $k - 1 - j$ is even). Multiplying by $T(\lambda')$ produces $T(\lambda') \in \Tp$ and terms $T_r(c)T(\lambda')$ with
\[
i(c^r,\lambda') = r\,i(c,\lambda') \le (k - 1)(N - 2) < kN = n,
\]
which lie in $\Tp$ by the induction hypothesis. Thus $T_k(c)T(\nu) \in \Tp$. The two decreases in intersection number used in
this case are illustrated in
Figure~\ref{fig:tbp-multiplicity}.

\begin{figure}[htbp]
    \centering
    \includegraphics[width=0.95\linewidth]
        {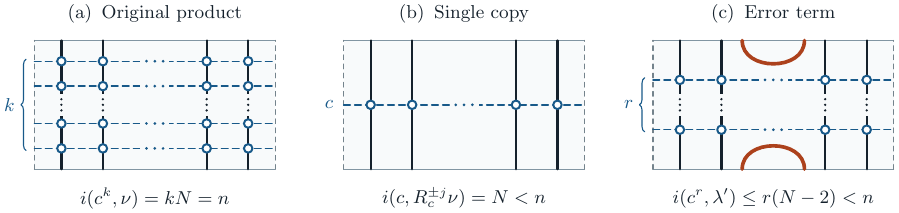}
    \caption{Case~2 of Theorem~\ref{thm:two}, where $\mu=c^k$,
    $k\geq 2$, and $N=i(c,\nu)$.
    The dashed horizontal curves represent parallel
    copies of $c$.
    (a) The original intersection number is
    $i(c^k,\nu)=kN=n$.
    (b) A single copy of $c$ meets $R_c^{\pm j}\nu$
    in $N<n$ points.
    (c) For the error terms, the turnbacks can be
    pushed off all $r$ copies of $c$.
    Since $r\leq k-1$ and $i(c,\lambda')\leq N-2$,
    we obtain
    $i(c^r,\lambda')\leq (k-1)(N-2)<n$
    for $N\geq 2$. If $N=1$, the error terms vanish.}
    \label{fig:tbp-multiplicity}
\end{figure}

\item \emph{Case 3: $\mu = c$ is a single curve with multiplicity $1$.}
If $\nu = d$ is also a single curve with multiplicity $1$, then $T(\mu)T(\nu) = cd \in \Tp$ by hypothesis. Otherwise $\nu$ either has at least two distinct components or has a single component with multiplicity at least $2$. Applying the reflection anti-automorphism
(see Figure~\ref{fig:tbp-reflection}), it suffices
to show that $T(\nu)c = \overline{c\,T(\nu)} \in \Tp$.
Since $i(\nu,c) = n$ and every component of $\nu$
meets $c$, this is already covered by Case~1 or Case~2.

\begin{figure}[htbp]
    \centering
    \includegraphics[width=0.8\linewidth]
        {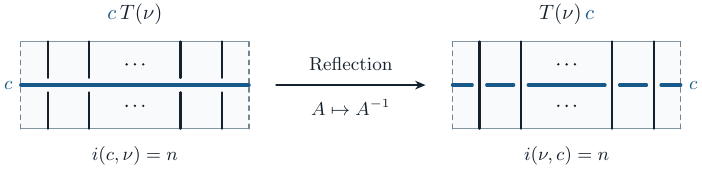}
    \caption{Case~3 of Theorem~\ref{thm:two}.
Reflection in the thickening interval reverses
the order of multiplication and sends $A$ to
$A^{-1}$, preserving positivity and the geometric
intersection number.}
    \label{fig:tbp-reflection}
\end{figure}

\end{itemize}

For bands, replace $T$ and $\Tp$ by $S$ and $\mathcal{S}^+$, and apply the band versions of Proposition~\ref{prop:top} and Proposition~\ref{prop:exact} (in Case~2, each $S_{k-1-j}(c)S(\lambda')$ lies in $\mathcal{S}^+$ directly by the induction hypothesis, since $i(c^{k-1-j},\lambda') \le (k - 1)(N - 2) < n$).
\end{proof}

\begin{proof}[Proof of Corollary~\ref{cor:B}]
On every compact oriented surface other than the closed torus, the band basis of the $\mathfrak{gl}_2$ skein algebra has structure constants in $\NN[(-q)^{\pm 1}]$ \cite[Thm.~4.7, Lemma~4.3]{Q22}. The first half of the proof of \cite[Prop.~2.15]{QW21} (numbering of arXiv:1806.03416v1), written for bracelets, applies verbatim to bands and yields positivity of the band basis in $\cS(\Sigma)$. Since every curve is a band and each band is a sum of bracelets by~\eqref{eq:tri}, we obtain $xy \in \Tp$ for all curves $x, y$, and Theorem~\ref{thm:two} applies.
\end{proof}

\begin{remark}\label{rem:final}
Nothing in the proofs requires $\Sigma$ to be closed, so all arguments carry over directly to compact oriented surfaces with boundary when boundary-parallel curves $\bd$ enter the bracelet basis via $T_k(\bd)$. This matches the convention of \cite{MQ23}, so Corollary~\ref{cor:B} also recovers \cite[Thm.~9.10]{MQ23} for surfaces with boundary. Moreover, Theorem~\ref{thm:two} extends to Muller's skein algebra of a marked surface $(\Sigma, M)$ \cite{Mul16} (over $\ZZ[A^{\pm 1/2}]$, with bar-invariant products of arcs and positivity in $\NN[A^{\pm 1/2}]$): the same induction on the interior crossing number $i(\mu,\nu)$ reduces positivity to products of two single curves or arcs. Indeed, for a closed curve $c$, a thin collar of $c$ avoids $\bd\Sigma$ and Propositions~\ref{prop:top} and~\ref{prop:exact} apply verbatim, whereas for an arc $a$ of multiplicity $k \ge 2$ no Chebyshev polynomial is applied and Case~2 follows directly from $a^k T(\nu) = a^{k-1}(a\,T(\nu))$ and Muller's inequality (since $i(a, a\,T(\nu)) \le i(a,\nu)$).
\end{remark}

\section*{Acknowledgments}

The idea to investigate Thurston's positive basis conjecture was first brought to the attention of the first author by E.~Gorsky back in 2018. The last two authors are grateful to Andrii Liashyk for letting them use his office.


This project started in Spring 2025 as the master's thesis of the second author, in which we developed computer algebra software computing the structure constants of the genus two skein algebra in Dehn--Thurston coordinates and outlined the general structure of the proof.

\textit{AI Statement:} Extensive interaction with large language models resulted in the intersection number recursion, which not only proves the previously open case of the closed genus two surface, but also applies to general surfaces. The final version of the proof presented in this manuscript was manually verified and revised by the authors. The authors take full responsibility for the contents of this manuscript.

\bibliographystyle{unsrt}
\bibliography{ref}
\end{document}